\documentclass[11pt]{article}
\usepackage[T1]{fontenc}
\usepackage{lmodern}
\usepackage{amsmath,amssymb,amsthm}
\usepackage[margin=1in]{geometry}
\usepackage[hidelinks]{hyperref}
\usepackage{xcolor,tikz}
\newif\ifmarkrevisions
\markrevisionstrue
\definecolor{revisionred}{RGB}{165,25,35}
\newcommand{\revisionink}{\ifmarkrevisions\color{revisionred}\fi}
\DeclareRobustCommand{\rev}[1]{{\revisionink #1}}
\usepackage{booktabs}
\usepackage{enumitem}
\usepackage[all]{xy}
\usepackage{todonotes}

\newtheorem{theorem}{Theorem}[section]
\newtheorem{lemma}[theorem]{Lemma}
\newtheorem{proposition}[theorem]{Proposition}
\newtheorem{corollary}[theorem]{Corollary}

\theoremstyle{definition}
\newtheorem{definition}[theorem]{Definition}
\newtheorem{example}[theorem]{Example}

\newtheorem{remark}[theorem]{Remark}

\newcommand{\id}{\operatorname{id}}

\def\Inj{\operatorname{Inj}}
\def\op{\operatorname{op}}

\def\A{\mathcal{A}}
\def\C{\mathcal{C}}
\def\D{\mathcal{D}}
\def\Ical{\mathcal{I}}

\def\ZZ{\mathbb{Z}}

\def\hocolim{\OP{hocolim}}
\def\obj{\OP{obj}}

\def\Top{\mathbf{Top}}

\newcommand{\RP}{\mathbb{RP}}

\newcommand{\OP}[1]{\operatorname{#1}}
\newcommand{\comp}[1]{\OP{comp}(#1)}
\newcommand{\xto}[1]{\xrightarrow{#1}}
\newcommand{\cl}[1]{\overline{#1}}

\title{Permutation Complexes and Suspension Spaces}
\author{Assaf Libman\thanks{Supported by the Leverhulme Trust grant VP1-2025-020}}
\date{}

\begin{document}
\maketitle

\begin{abstract}
We prove that every permutation complex is homotopy equivalent to a suspension space.
We give an explicit description of the desuspension space and use it to prove that the double suspension of every finite simplicial complex is homotopy equivalent to some permutation complex.
We also present a cyclic subgroup of order $7$ in $S_8$ whose associated permutation complex is homotopy equivalent to $\Sigma\RP^2$.
\end{abstract}

\section{Statement and conventions}

\subsection{The main result}

An injective word in a finite alphabet $\A$ is a word all of whose letters are distinct.
For a collection $U$ of such words, denote by $\cl{U}$ the poset of all nonempty subwords of the words in $U$.
Its order complex $\Delta(\cl{U})$ is a simplicial complex whose geometric realisation $X(U)$ is the complex of injective words associated to $U$.
Note that we always close $U$ to formation of subwords.

Chach\'olski, Levi and Meshulam~\cite[Definition~1.4]{CLM} studied a special case of this construction when $U$ consists of the one-line words representing a collection of permutations in $S_n$.
These are called permutation complexes.
The main result of this paper is the following theorem.

\begin{theorem}\label{thm:suspension}
Let $U$ be a finite, nonempty collection of injective words on a finite alphabet $\A$.
Suppose that some letter $v \in \A$ occurs in every word of $U$.
Then there is a nonempty finite poset $Y$ such that 
\[
 X(U)\simeq\Sigma |\Delta(Y)|,
\]
where $\Sigma$ denotes unreduced suspension.
\end{theorem}

\begin{corollary}\label{cor:free fundamental group}
With the hypotheses of Theorem \ref{thm:suspension}, $\pi_1(X(U))$ is a free group.
\end{corollary}

For permutation complexes this recovers Govc's freeness theorem~\cite[Theorem~1]{Govc26}.

\begin{corollary}\label{cor:permcx suspension}
For every $n\geq1$ and every nonempty $T\subseteq S_n$, the permutation complex $X(T)$ is homotopy equivalent to a suspension space and its fundamental group is free.
\end{corollary}

\subsection{Applications}
The poset $Y$ of Theorem~\ref{thm:suspension} has an explicit description. We use it in two applications.

Chach\'olski, Levi and Meshulam proved in \cite[Theorem~1.5]{CLM} that for every finite simplicial complex $K$ there are $n \geq 1$ and $d \geq 0$ such that  $\Sigma^d |K| \simeq X(T)$ for some $T \leq S_n$. 
Their explicit construction in \cite[Theorem~2.5]{CLM} gives the suspension exponent $d=2r-1$, where $r$ is the order dimension of the poset of nonempty faces of $K$, i.e. the least number of linear orders whose intersection is that poset.
We show that $d \leq 2$.

\begin{theorem}\label{thm:d=2}
For any finite simplicial complex $K$ there exists some $n \geq 1$ and $U \subseteq S_n$ such that $X(U) \simeq \Sigma^2|K|$.
\end{theorem}  

The idea of the proof is to show that $\Sigma|K|$ can always be realised by the poset $Y$ of Theorem~\ref{thm:suspension}.

\paragraph{Question:}
Is it true that for any nonempty finite simplicial complex $K$ there exists some $n$ and $T \subseteq S_n$ such that $X(T) \simeq \Sigma |K|$ ?

\medskip

In the second application we find $G \leq S_8$, a cyclic subgroup of order $7$, such that $X(G) \simeq \Sigma \RP^2$.

\begin{theorem}\label{thm:Sigma RP2}
Let $G$ be the cyclic subgroup of $S_8$ generated by 
\[
 g=(1\,2\,4\,8\,5\,7\,3).
\]
Then $G$ is cyclic of order $7$, fixes the letter $6$, and
$\displaystyle{X(G)\simeq\Sigma\RP^2}$.
\end{theorem}

The fact that $G$ in Theorem \ref{thm:Sigma RP2} is not transitive is not a coincidence.

\begin{proposition}\label{prop:no derangements RP2}
Let $n>1$ and $G\leq S_n$.
If $X(G)$ has the rational homology of a point then $G$ cannot contain a derangement.
In particular, $G$ cannot be transitive.
\end{proposition}

It follows that no transitive subgroup $G$ of $S_n$ exists such that $X(G)$ is homotopy equivalent to some suspension of $\RP^2$.
In particular, if $G$ is cyclic and $X(G)$ has the rational homology of a point, a generator fixes a letter and hence all of $G$ fixes that letter.

\paragraph{ AI-human declaration.} 
The proof of Theorem \ref{thm:d=2} in Section \ref{sec:double} was obtained by ChatGPT 6.3 after seeding the main idea, namely the realisability of the suspension of any finite simplicial complex by the poset $Y(U)$.
Theorem \ref{thm:Sigma RP2} was found by ChatGPT 6.2 by a simple prompt. 
We did not expect to realise $\Sigma\RP^2$ by means of a {\em cyclic} subgroup of $S_n$.
ChatGPT's original proof was obtained by brute force calculation of the homology of $X(G)$, a step that is impossible for a human to check.
We then prompted ChatGPT to use Theorem \ref{thm:suspension} instead, in order to obtain the ``humanised'' proof in Section \ref{sec:RP2}.

\section{Background and preliminary results}\label{sec:background}

\subsection{Posets and small categories}

Throughout, we will interchangeably regard a {\bf poset} as a small category in which there is a unique arrow $a \to b$ if $a \leq_P b$ and no arrows if $a \nleq_P b$.
A subposet $Q \subseteq P$ is called {\bf induced} if for any $a,b \in Q$, if $a \leq_P b$ then $a \leq_Q b$.
That is, $Q$ is a full subcategory of $P$.
An induced subposet is a {\bf lower ideal} if for any $a \leq_P  b$ in $P$, if $b \in Q$ then $a \in Q$ (and hence $a \leq_Q b$).

Any poset gives rise to a simplicial complex $\Delta(P)$ called the {\bf order complex} of $P$.
Its simplices are all the nonempty linearly ordered subsets of $P$, i.e. chains $p_0 < \cdots <p_n$ in $P$.

Recall that the {\bf nerve} of a small category $\C$ denoted $N(\C)$ is the simplicial set which at degree $k \geq 0$ is the set of all chains $c_0 \to \cdots \to c_k$ (arrows may be the identity).
It is well known that upon geometric realisation $|N(P)| \cong |\Delta(P)|$.
For a small category $\C$ we will tend to write $|\C|$ instead of $|N(\C)|$.
Functors $f \colon \C \to \D$ give rise to maps $|f| \colon |\C| \to |\D|$.
A natural transformation $f \Rightarrow g$ of functors $f,g \colon \C \to \D$ of small categories induces homotopic maps $|f|, |g| \colon |\C| \to |\D|$.

If $P,Q$ are posets regarded as small categories, it is clear that a functor $f \colon P \to Q$ is the same as an order preserving map and that natural transformation $f \Rightarrow g$ is precisely the requirement $f \leq g$, i.e. $f(c) \leq g(c)$ for all $c\in P$.

\begin{proposition}\label{prop:order-homotopy}
If $f,g \colon P \to Q$ are order preserving maps between posets such that $f \leq g$ then $|f|,|g| \colon |P| \to |Q|$ are homotopic.
\end{proposition}

A central tool in this paper is Quillen's Theorem~A~\cite[\S1]{QuillenK}.
Let $\Phi \colon \C \to \D$ be a functor of small categories and let $d \in \D$.
Recall that the comma category $(\Phi \downarrow d)$ is the category whose objects are pairs $(c,D)$ where $c \in \obj(\C)$ and $D \in \D(\Phi(c),d)$ and morphisms $(c,D) \to (c',D')$ are $C \in \C(c,c')$ such that $D' \circ \Phi(C) =D$.

\begin{theorem}\label{thm:Quillen A}
Let $\Phi \colon \mathcal{C} \to \mathcal{D}$ be a functor of small categories.
If $(\Phi\downarrow d)$ has contractible nerve for every $d\in\D$, then $|\Phi|\colon|\C|\to|\D|$ is a homotopy equivalence. The same conclusion holds if $(d\downarrow\Phi)$ has contractible nerve for every $d$.
\end{theorem}

If $\Phi\colon P\to Q$ is a map of posets and $y\in Q$, the comma categories $(\Phi\downarrow y)$ and $(y\downarrow\Phi)$ are the induced subposets of $P$ on
\[
 \{x\in P:\Phi(x)\leq_Q y\}
 \qquad\text{and}\qquad
 \{x\in P:y\leq_Q\Phi(x)\},
\]
respectively.

\subsection{colimits and homotopy colimits}

We work in the category of compactly generated spaces. 
The {\bf colimit} of a functor $F\colon\C\to\Top$ is the coend $F\otimes_\C *$, with $*$ the constant right $\C$-diagram. 
A model for its {\bf homotopy colimit} is $F\otimes_\C E$, with $E(c)=|c\downarrow\C|$ and structure maps given by precomposition. 
We use the simplicial replacement described below. 
For pointed diagrams we distinguish the unpointed homotopy colimit $\hocolim_\C F$ from the {\bf pointed homotopy colimit} $\hocolim_\C^*F$ where the coend is taken in $\Top^*$ instead of $\Top$. 
The spaces used below are CW spaces with basepoints that are subcomplexes. Iterated (homotopy) colimits over a product category commute by the coend formula.

There is another description of the homotopy colimit by means of the {\bf simplicial replacement} construction.
This is a simplicial space, i.e. simplicial object in the categories $\Top$ or $\Top^*$ where the space in degree $k \geq 0$ is 
\[
\coprod_{c_0 \to \cdots \to c_k} F(c_0)
\]
for all chains of length $k$ of morphisms $c_i \to c_{i+1}$ in $\C$.
Similarly, in the pointed category $\Top^*$ the space at degree $k$ of the simplicial replacement is
\[
\bigvee_{c_0 \to \cdots \to c_k} F(c_0).
\]
The face maps use the structure maps of $F$ and composition in $\C$.
The basepoints give a section $\hocolim_\C *\to\hocolim_\C F$ and note that $\hocolim_\C *$ is the {\bf nerve} of $\C$ denoted $|\C|$.
Collapsing this section turns the coproducts into the displayed wedges.
For well-pointed CW spaces the inclusion is a cofibration, giving a cofibre sequence
\[
|\C|\longrightarrow\hocolim_\C F\longrightarrow\hocolim_\C^*F.
\]

\subsection{Homotopy colimits over crowns}\label{susec:crowns}

\begin{definition}\label{def:crown cat}
Let $n \geq 2$.
The {\bf crown} category $\C_n$ is the small category with objects $v_i,e_i$ for all $i \in \ZZ/n$ and nonidentity morphisms $e_i \to v_i$ and $e_i \to v_{i+1}$.
\[
\begin{tikzpicture}[x=1.55cm,y=1cm,baseline=(current bounding box.center),
                     every node/.style={inner sep=2pt}]
  \foreach \i/\lab in {0/0,1/1,2/2,4/{n-2},5/{n-1}}{
    \node (V\i) at (\i,0) {$v_{\lab}$};
    \node (E\i) at (\i,-.69) {$e_{\lab}$};
    \draw[->] (E\i) -- (V\i);
  }
  \node (V3) at (3,0) {$\cdots$};
  \node at (3,-.69) {$\cdots$};
  \foreach \i/\j in {0/1,1/2,2/3,4/5}{\draw[->] (E\i) -- (V\j);}
  \draw[->,rounded corners=6pt,black]
    (E5.south) -- (5,-1.06) -- (-.42,-1.06) -- (-.42,0) -- (V0.west);
\end{tikzpicture}
\]
We can replace the arrows $e_i \to v_{i+1}$ to $e_i \to v_{i + \zeta}$ where $\zeta \in \ZZ/n$ is a generator; this may be convenient later.
\end{definition}
Crucially, in $\C_n$ there are no two composable non-identity morphisms.
Hence any choice of (pointed) spaces $F(v_i)$ and $F(e_i)$ and (pointed) maps $F(e_i) \to F(v_i)$ and $F(e_i) \to F(v_{i+1})$ give rise to a functor $F \colon \C_n \to \Top$ or $\Top^*$.

\begin{example}\label{example:crown null}
Let $\C=\C_n$ be a crown.
Let $X$ be a based CW space. Set $F(v_i)=F(e_i)=X$ for every $i$ and take $F(e_i\to v_i)=\id_X$ and $F(e_i\to v_{i+1})$ constant at the basepoint.
Then
\[
\hocolim_\C^* F \simeq *.
\]
The same holds if $F(e_i) \to F(v_{i+1})$ are the identity and $F(e_i) \to F(v_i)$ are the maps to the basepoint.
\begin{proof}
There are no nondegenerate chains of length two. 
The two arrow cylinders at $e_i$ therefore form one cylinder $X\times[0,1]$ between $v_i$ and $v_{i+1}$. 
The pointed construction collapses the basepoint section to get $T_i=X \wedge [0,1]_+$ where $[0,1]_+$ denotes a disjoint basepoint.
To form the pointed homotopy colimit each $T_i$ is glued to $T_{i+1}$ by collapsing $X \times \{1\}$ in $T_i$ to the basepoint in $T_{i+1}$.
Since $T_i/X \times \{1\}$ is the reduced cone $CX$, it follows that  $\hocolim^*_\C F$ becomes the wedge sum of $n$ reduced cones $CX$, hence it is contractible. 
\end{proof}
\end{example}

\begin{example}\label{example:crown RP2}
Let $\C=\C_n$ be a crown where $n$ is odd.
Let $F \colon \C \to \Top^*$ be the functor with $F(v_i),F(e_i)=S^1$ and $F(e_i) \to F(v_i)$ the identity and $F(e_i) \to F(v_{i+1})$ is the based degree $-1$ map, say, the reflection map.
Then
\[
\hocolim_\C^* F \simeq \RP^2.
\]
\begin{proof}
The two arrow cylinders at each $e_i$ form a single cylinder $T_i=S^1\times[0,1]$.
To form the unpointed homotopy colimit we glue $T_i$ to $T_{i+1}$ along their boundary $S^1$ using a reflection.
Since $n$ is odd, the result is the mapping torus $S^1 \times [0,1]$ with the boundary components glued by a reflection.
This is the Klein bottle.
To obtain the pointed homotopy colimit we need to quotient out by the line segments $\{x_0\} \times [0,1]$ in each $T_i$, namely the line segment $\{x_0\} \times [0,1]$ in the presentation above of the Klein bottle.
This is $\RP^2$.
\end{proof}
\end{example}

The next lemma is stated for functors into $\Top^*$ because this is the form we will need it.
It can be easily modified to hold for functors from crowns into $\Top$.

\begin{lemma}\label{lem:crown homotopy natural transformation}
Fix $\C = \C_n$ a crown.
Let $A,B \colon \C \to \Top^*$ be diagrams of well-pointed spaces.
Suppose there are based weak homotopy equivalences $\Phi(c):A(c)\to B(c)$ at all objects and that the following squares commute up to pointed homotopy.
\begin{equation}\label{eqn:crown homotopy squares}
\xymatrix{
A(v_i)
\ar[d]_{\Phi(v_i)}
&
A(e_i)
\ar[r]
\ar[l]
\ar[d]_{\Phi(e_i)}
&
A(v_{i+1})
\ar[d]^{\Phi(v_{i+1})}
\\
B(v_i)
&
B(e_i)
\ar[r]
\ar[l]
&
B(v_{i+1})
}
\end{equation}
Then there are functors $E,F \colon \C \to \Top^*$  together with (bona-fide) natural transformations $A \xrightarrow{j_0} E \xleftarrow{j_1} F \xrightarrow{\phi} B$ which are object-wise weak equivalences, hence induce weak equivalences
\[
\hocolim^*_\C A \xrightarrow{\simeq} \hocolim^*_\C E \xleftarrow{\simeq} \hocolim^*_\C F \xrightarrow{\simeq} \hocolim^*_\C B.
\]
In particular, if $A,B$ are diagrams of based CW complexes with cellular maps, then $\hocolim^*_\C A \simeq \hocolim^*_\C B$. 
\end{lemma}

\begin{proof}
Let $I_+$ denote the interval $[0,1]$ together with a disjoint basepoint.
By assumption for every $i \in \ZZ/n$  there is a (pointed) homotopy  $h_i^L \colon I_+ \wedge A(e_i) \to B(v_i)$ from $\Phi(v_i) \circ A(e_i \to v_i)$ to $B(e_i \to v_i) \circ \Phi(e_i)$.
Similarly,  there are homotopies  $h_i^R \colon I_+ \wedge A(e_i) \to B(v_{i+1})$ from $\Phi(v_{i+1}) \circ A(e_i \to v_{i+1})$ to $B(e_i \to v_{i+1}) \circ \Phi(e_i)$.
That is, if $j_0$ and $j_1$ denote the two inclusions $A(e_i) \to I_+ \wedge A(e_i)$ to $\{0,1\} \subseteq I$, then
\begin{align*}
& 
h^L_i \circ j_0 = \Phi(v_i) \circ A(e_i \to v_i) 
&&
h^L_i \circ j_1 = B(e_i \to v_i) \circ \Phi(e_i)
\\
&
h^R_i \circ j_0 = \Phi(v_{i+1}) \circ A(e_i \to v_{i+1}) 
&&
h^R_i \circ j_1 = B(e_i \to v_{i+1}) \circ \Phi(e_i)
\end{align*}
Clearly, $j_0, j_1$ are (pointed) homotopy equivalences. 
Let $E \colon \C \to \Top^*$ be the functor with $E(v_i)=B(v_i)$ and $E(e_i)=I_+ \wedge A(e_i)$ and morphisms $E(e_i) \to E(v_i)$ and $E(e_i) \to E(v_{i+1})$ are given by
\[
\xymatrix@1{
B(v_i)
&
I_+ \wedge A(e_i)
\ar[l]_{h^L_i}
\ar[r]^{h^R_i}
& 
B(v_{i+1}).
} 
\]
This is well defined since $\C$ has no composable non-identity morphisms.
Similarly, define $F \colon \C \to \Top^*$ by $F(v_i) =B(v_i)$ and $F(e_i)=A(e_i)$ and morphisms $F(e_i) \to F(v_i)$ and $F(e_i) \to F(v_{i+1})$ are given by
\[
\xymatrix@1{
B(v_i)
&
A(e_i)
\ar[l]_{h^L_i \circ j_1}
\ar[r]^{h^R_i \circ j_1}
& 
B(v_{i+1}).
} 
\]
The following diagram is easily checked to be commutative
\[
\xymatrix{
A 
\ar[d]
&
A(v_i)
\ar[d]_{\Phi(v_i)}^\simeq
&
A(e_i)
\ar[l]_{A(e_i \to v_i)}
\ar[r]^{A(e_i \to v_{i+1})}
\ar[d]^{j_0}_\simeq
&
A(v_{i+1})
\ar[d]^{\Phi(v_{i+1})}_\simeq
\\
E 
&
B(v_i)
&
I_+ \wedge A(e_i)
\ar[l]_{h_i^L}
\ar[r]^{h_i^R}
&
B(v_{i+1})
\\
F 
\ar[u] \ar[d]
&
B(v_i)
\ar[u]^{\OP{id}}
\ar[d]_{\OP{id}}
&
A(e_i)
\ar[l]_{h_i^L \circ j_1}
\ar[r]^{h_i^R \circ j_1}
\ar[u]_{j_1}^{\simeq}
\ar[d]^{\Phi(e_i)}_\simeq
&
B(v_{i+1})
\ar[u]_{\OP{id}}
\ar[d]^{\OP{id}}
\\
B 
&
B(v_i)
&
B(e_i)
\ar[l]^{B(e_i \to v_i)}
\ar[r]_{B(e_i \to v_{i+1})}
&
B(v_{i+1}).
}
\]
All vertical maps are weak homotopy equivalences. These three strict natural transformations induce weak equivalences on pointed homotopy colimits by homotopy invariance of the simplicial replacement for well-pointed spaces. 
For cellular diagrams of based CW complexes the realisations have CW type, so Whitehead's theorem gives the last assertion.
\end{proof}

\subsection{Complexes of injective words}

Let $\A$ be a finite alphabet.
An injective word is a word in which each letter appears at most once.
Write $\Inj(\A)$ for the collection of all injective words in $\A$.

Let $U$ be a collection of injective words in $\A$.
Its closure $\cl{U}$ is the collection of all nonempty subwords of words $u \in U$.
This is a partially ordered set with respect to subword inclusion.
The {\bf complex of injective words} generated by $U$, denoted $X(U)$, is the geometric realisation of the simplicial complex $\Delta(\cl{U})$, i.e. the simplicial complex whose faces are the linearly ordered subsets of $\cl{U}$.

Every permutation $\sigma \in S_n$ gives rise to an injective word $w=\sigma(1) \sigma(2) \cdots \sigma(n)$ in the alphabet $[n]=\{1,\dots,n\}$.
Any $T \subseteq S_n$ then gives a collection of injective words which we abusively denote by $T$.
The complex $X(T)$ is called a {\bf permutation complex}.
These were introduced and first studied by Chach\'olski, Levi and Meshulam in \cite{CLM}.
Farmer computed the homology of the complex of all nonempty injective words~\cite{Farmer}. Bj\"orner and Wachs obtained the homotopy equivalence
$X(S_n)\simeq\bigvee_{d_n}S^{n-1}$, where $d_n$ is the number of derangements in $S_n$~\cite{BW}. See also \cite[Theorem~1.2]{CLM}.


%
%
\section{Desuspending complexes of injective words}\label{sec:desuspension}

In this section we fix a nonempty set $U$ of injective words in the alphabet $[n]=\{1 , \dots, n\}$. 
Let $\cl{U}$ denote the poset of all the nonempty subwords of the words in $U$.
Throughout this section we assume that
\[
\text{There exists a letter $v \in [n]$ which appears in every $u \in U$.}
\]
Our ultimate goal is to prove that $|\cl{U}|$ is a suspension space.

\begin{definition}\label{defn:compatible pairs}
Call a pair $(u,z)$ of nonempty injective words in $\cl{U}$ {\bf compatible} if it satisfies one of the following conditions:
\begin{enumerate}[label=(\roman*)]
\item The alphabets of $u$ and $z$ are disjoint and $uz\in\cl{U}$.
\item The words share exactly one letter, which is both the last
letter of $u$ and the first letter of $z$, and their concatenation
with that shared letter written only once belongs to \rev{$\cl{U}$}.
\end{enumerate}
Denote the resulting concatenated or merged word by $u\star z$.
\end{definition}

\begin{example}
$(ab,cd)$ is compatible if $abcd\in \cl{U}$, and $(ab,bc)$ is compatible if $abc\in \cl{U}$.
\end{example}

Given two posets $P,Q$ we equip $P \times Q$ with the product partial order, i.e. $(p,q) \leq (p',q')$ if and only if $p \leq p'$ and $q \leq q'$.

\begin{definition}\label{defn:Q}
Let $U$ be a set of injective words.
Let $\comp{U}$ be the induced sub-poset of $\cl{U} \times \cl{U}$ defined by
\[
 \comp{U}=\{(u,z)  \ : \ (u,z)\text{ is compatible}\} \subseteq \cl{U} \times \cl{U}.
\]
Let $\pi_1, \pi_2 \colon \comp{U} \to \cl{U}$ be the composition of the inclusion $\comp{U} \subseteq \cl{U} \times \cl{U}$ \rev{with} the two projections, i.e. 
\[
 \pi_1,\pi_2: \comp{U} \longrightarrow \cl{U},\qquad \pi_1(u,z)=u,\quad \pi_2(u,z)=z.
\]
\end{definition}

\begin{remark}
Both $\pi_1$ and $\pi_2$ are surjective.
Indeed, if $w = w_1 \cdots w_k \in \cl{U}$ is a word of length $k$ then both $(w_1,w)$ and $(w,w_k)$ are in $\comp{U}$.
\end{remark}

\begin{lemma}\label{lem:Q ideal}
$\comp{U}$ is a lower ideal in $\cl{U} \times \cl{U}$. 
\end{lemma}

\begin{proof}
We need to prove that $(u',z') \leq (u,z) \implies (u',z') \in \comp{U}$ for any $(u,z) \in \comp{U}$ and any $(u',z') \in \cl{U} \times \cl{U}$.
This follows directly from the definition of compatible pairs and the fact that by definition $\cl{U}$ is closed to formation of (non-empty) subwords.
\end{proof}

\begin{lemma}[Projection lemma]\label{lem:projection}
Let $S \subseteq \cl{U}$ be an induced subposet.
Let $\tilde{S}_1$ and $\tilde{S}_2$ be the induced subposets of $\comp{U}$ defined by
$\tilde{S}_1 = \pi_1^{-1}(S)$ and $\tilde{S}_2=\pi_2^{-1}(S)$.
Then the restrictions of $\pi_1$ and $\pi_2$ to $\tilde{S}_1$ and $\tilde{S}_2$
\[
 \pi_1 \colon \tilde{S}_1\longrightarrow S,
 \qquad \pi_2 \colon  \tilde{S}_2 \longrightarrow S
\]
induce homotopy equivalences on nerves.
\end{lemma}

\begin{proof}
We will apply Quillen's Theorem A (Theorem \ref{thm:Quillen A}) to $\pi_1$ and $\pi_2$.
Fix some $u\in S$. 
Then
\[
(u \downarrow \pi_1) = \{(u',z)\in \comp{U} \, : \, u'\in S,\ u\leq u'\}.
\]
With this notation, the map
\[
 r \colon (u \downarrow \pi_1) \longrightarrow (u \downarrow \pi_1),\qquad r(u',z)=(u,z),
\]
is well-defined, because deleting letters from the first component preserves compatibility.
It is order-preserving because the first coordinate is constant and the second is unchanged.
It satisfies $r\leq\id$, and is a retraction onto the induced subposet
\[
 D_u=\{(u,z)\in \comp{U}\} \subset (u \downarrow \pi_1).
\]
Therefore, the inclusion of $i \colon D_u \to (u \downarrow \pi_1)$ and the retraction $r$ are homotopy inverses on nerves by Proposition \ref{prop:order-homotopy}.
That is,
\begin{equation}\label{eqn:Du simeq comma}
|(u \downarrow \pi_1)| \simeq |D_u|.
\end{equation}

Let $a$ be the last letter of $u$ (it is not empty by definition). 
Notice that $(u,a)$ is a compatible pair, hence $(u,a) \in D_u$.
Define an endomorphism of $D_u$ by
\[
 c(u,z)=
 \begin{cases}
 (u,z),&\text{if }z\text{ begins with }a,\\
 (u,az),&\text{otherwise}.
 \end{cases}
\]
In the second case, compatibility implies that $u,z$ are disjoint.
Prepending $a$ to $z$ produces an overlapping compatible pair with exactly the
same merged word. Hence $c$ is well-defined. It is order-preserving since
prepending $a$ to $z$ when absent preserves subword inclusions, including
when the larger word already begins with $a$.
It follows that
\[
\id_{D_u}\leq c \geq \operatorname{const}_{(u,a)}.
\]
It follows that $|D_u| \simeq *$, hence by \eqref{eqn:Du simeq comma} $|(u \downarrow \pi_1)| \simeq *$.
Then $\pi_1 \colon \tilde{S}_1 \to S$ induces a homotopy equivalence on nerves by Quillen's Theorem A.

For $\pi_2$, the upper fibre over $z$ consists of pairs $(u,z')$ with $z\leq z'$. The map $(u,z')\mapsto(u,z)$ retracts it onto the exact fibre. If $b$ is the first letter of $z$, append $b$ to $u$ whenever it is absent. This order-preserving map dominates both the identity and the constant map to $(b,z)$, giving the contraction as above.
\end{proof}

\begin{definition}\label{defn:prefix-suffix-ideals}
Let $U$ be a collection of injective words such that for some letter $a$ in the alphabet, every word in $U$ contains $a$.
For any $\sigma \in U$ write
\[
\sigma = L_\sigma a R_\sigma
\]
where either $L_\sigma$ and $R_\sigma$ may be empty.
Define the induced subposets of $\cl{U}$
\begin{align*}
\cl{U}_{La} &= \{ w \in \cl{U} : w\leq L_\sigma a \text{ for some }\sigma\in U\},
\\
\cl{U}_{aR} &= \{w\in \cl{U} : w\leq aR_\sigma\text{ for some }\sigma\in U\}.
\end{align*}
\end{definition}

\begin{remark}\label{remark:ULUR ideals}
By their definition, $\cl{U}_{La}$ and $\cl{U}_{aR}$ are lower ideals in $\cl{U}$.
\end{remark}

\begin{lemma}\label{lem:prefix-suffix-contractible}
The spaces \(|\cl{U}_{La}|\) and \(|\cl{U}_{aR}|\) are contractible.
\end{lemma}

\begin{proof}
Define $\alpha \colon \cl{U}_{La} \to \cl{U}_{La}$ as follows.
\[
 \alpha(w)=
 \begin{cases}
 wa,& \text{if $a$ is absent in $w$ }\\
 w ,&\text{otherwise}.
 \end{cases}
\]
This is well defined because in the first case resulting word $wa$  is a subword of the same \(L_\sigma a\) that witnesses \(w \in \cl{U}_{La}\). 
Whenever $a$ occurs in a word of $\cl{U}_{La}$, it is necessarily the last letter. 
It follows that \(\alpha\) preserves the subword order, including when only the larger of two words contains $a$.
Thus,
\[
 \id_{\cl{U}_{La}} \leq \alpha \geq \operatorname{const}_a.
\]
It follows from Proposition \ref{prop:order-homotopy} that $|\cl{U}_{La}| \simeq *$.
Dually, prepending $a$ when absent gives an order-preserving map \(\beta : \cl{U}_{aR}\to \cl{U}_{aR}\) with \(\id_{\cl{U}_{aR}} \leq \beta \geq\operatorname{const}_a\) which proves that $|\cl{U}_{aR}| \simeq *$.
\end{proof}

\begin{definition}\label{defn:compatible-pair-ideals}
Use the projections $\pi_1, \pi_2 \colon \comp{U} \to \cl{U}$ to define the induced subposets of $\comp{U}$
\[
 \comp{U}_{La} = \pi_1^{-1}(\cl{U}_{La}),\qquad \comp{U}_{aR}=\pi_2^{-1}(\cl{U}_{aR}).
\]
\end{definition}

\begin{remark}
Both $\comp{U}_{La}$ and $\comp{U}_{aR}$ are lower ideals in $\comp{U}$ because $\cl{U}_{La}$ and $\cl{U}_{aR}$ are lower ideals.
\end{remark}

\begin{lemma}\label{lem:compatible-pair-ideals-contractible}
The spaces $|\comp{U}_{La}|$ and $|\comp{U}_{aR}|$ are contractible.
\end{lemma}

\begin{proof}
It follows from Lemma~\ref{lem:projection} and Lemma~\ref{lem:prefix-suffix-contractible} that
\begin{equation}\label{eq:QAQB}
 |\comp{U}_{La}|\simeq |\cl{U}_{La}|\simeq *,\qquad |\comp{U}_{aR}|\simeq |\cl{U}_{aR}|\simeq *.
\end{equation}
\end{proof}

\begin{definition}\label{defn:desuspension}
For the chosen common letter $a$, the {\bf desuspension poset} is the induced subposet of $\comp{U} \subseteq \cl{U} \times \cl{U}$
\begin{equation}\label{eq:desuspensionposet}
 Y(U) = \comp{U}_{La} \cap \comp{U}_{aR}
 =\{(u,z)\in  \comp{U} : u \in \cl{U}_{La} ,\ z \in \cl{U}_{aR}\}.
\end{equation}
\end{definition}

\begin{remark}
The pair $(a,a)$ is an element of $Y(U)$.
\end{remark}

\begin{proof}[Proof of Theorem~\ref{thm:suspension}]
We first show that 
\[
\comp{U} = \comp{U}_{La} \cup \comp{U}_{aR}.
\] 
Consider some $(u,z)\in \comp{U}$.
Choose $\sigma \in U$ containing $u\star z$, and let $b$ be the last letter of $u$ (it may be equal to $a$). 
If $b$ occurs at or before $a$ in $\sigma$, then $u\leq L_\sigma a$, so $(u,z)\in \comp{U}_{La}$. 
Otherwise, every letter of $z$ occurs at or after $b$, hence after $a$. 
Thus, $z\leq R_\sigma$ and therefore $(u,z)\in \comp{U}_{aR}$.

It follows that $|\comp{U}| = |\comp{U}_{La}| \cup |\comp{U}_{aR}|$ because any chain in $\comp{U}$ must be contained in either $\comp{U}_{La}$ or $\comp{U}_{aR}$ since they are lower ideals.
Then $|\comp{U}_{La}| \cap |\comp{U}_{aR}|$ is a CW-subcomplex of $|\comp{U}|$ and Lemma~\ref{lem:compatible-pair-ideals-contractible} implies that
\[
| \comp{U}| \simeq \Sigma \left(|\comp{U}_{La}| \cap |\comp{U}_{aR}|\right).
\]
The description of $Y(U)$ in \eqref{eq:desuspensionposet} clearly implies that the desuspension space is $|Y(U)|$.
Lemma~\ref{lem:projection} applied with  $S=\cl{U}$ gives $|\comp{U}|\simeq|\cl{U}|$.
This completes the proof.
\end{proof}

\begin{proof}[Proof of Corollary \ref{cor:free fundamental group}]
Write $X(T)\simeq\Sigma Y$ by Theorem \ref{thm:suspension}. 
Let $Y_1,\ldots,Y_n$ be the path components of the finite CW-complex $Y$, and choose a basepoint $y_i$ in each. 
By the suspension decomposition of Turchin and Willwacher \cite[proof of Lemma 4.2, p. 776]{TurWill19},
\[
X(T)\simeq
\left(\bigvee_{i=1}^{n}\Sigma_{\mathrm{red}}(Y_i,y_i)\right)
\vee \bigvee^{\,n-1} S^1 .
\]
Each $Y_i$ is path connected, so its suspension is simply connected. 
Van Kampen’s theorem now gives $\pi_1(X(T))\cong F_{n-1}$.
\end{proof}

\begin{proof}[Proof of Corollary \ref{cor:permcx suspension}]
Every generating permutation contains every letter of $[n]$, so any
letter may serve as $v$ in Theorem~\ref{thm:suspension}.
\end{proof}

%
%
\section{Double suspensions as permutation complexes}\label{sec:double}

For an ordered alphabet $V=\{x_1<\cdots<x_m\}$ and a nonempty set $\Pi$ of permutations of $V$, let $I(\Pi)$ be the simplicial complex on $V$ whose faces are the nonempty subsets of $V$ whose elements written in increasing order form a subword of some $\pi\in\Pi$.

\begin{lemma}\label{lem:increasing-desuspension}
Suppose $m\geq1$. Write $w=x_2\cdots x_m$ and introduce a new letter $v$ at the end of the alphabet $V$.
Consider the following permutations of $V\cup\{v\}$,

\[
 T=\{\pi v:\pi\in\Pi\}\cup\{x_1vw\}.
\]
With common letter $v$ in Definition~\ref{defn:desuspension}, the following hold.
\[
|Y(T)|\simeq |I(\Pi)|,\qquad X(T)\simeq\Sigma|I(\Pi)|.
\]
\end{lemma}
\begin{proof}
Let $D$ be the subword poset generated by the words $\pi v \in T$.
Let $E$ be the subword poset generated by the single word $\alpha=x_1vw \in T$. 
By construction $\cl{T}=D \cup E$.
Put $R=D\cap E$. 
The words in $R$ avoiding $v$ are precisely the increasing words in $I(\Pi)$. 
The only words in $R$ containing $v$ are $v$ and $x_1v$ because $v$ is last in every $\pi v$ and second in $\alpha$. 
Thus, $R$ identifies with the nonempty face poset of $I(\Pi)\cup\Delta(\{x_1,v\})$, where the two complexes intersect only at $x_1$. 
In particular \[|R|\simeq |I(\Pi)|.\]

We now identify the desuspension poset $Y(T)$. 
First, $\cl{T}_{Lv}=D$ since $x_1v\in D$, indeed $\Pi \neq \varnothing$ and $x_1$ appears in any $\pi \in \Pi$. 
Next, $B=\cl{T}_{vR}$ consists of the nonempty subwords of $vw=v\alpha_{R}$, so $B\subseteq E$. 
In $Y(T)$, let $Y_D$ and $Y_E$ consist of the pairs $(u,z)$ whose merged word belongs to $D$ and $E$, respectively. 
These are lower ideals in $Y(T)$ because $D$ is a lower ideal in $\cl{T}$ by Remark~\ref{remark:ULUR ideals} and $E$ is a lower ideal since it consists of all nonempty subwords of $\alpha$.  Then $Y(T)=Y_D \cup Y_E$ since $\cl{T}=D \cup E$.

Consider the poset map $\pi_2 \colon \comp{D} \xrightarrow{(u,z) \mapsto z} D$ in Lemma~\ref{lem:projection}.
Set $S=D \cap B = R \cap B$, an induced subposet of $D$.
We claim that $\pi_2^{-1}(S)=Y_D$.
To see this, consider $(u,z) \in \pi_2^{-1}(S)$.
Then by definition $u,z \in D$ and $u \star z \in D$. Furthermore, $z \in S$ which implies that $u \in D=\cl{T}_{Lv}$ and $z \in D \cap B = \cl{T}_{Lv} \cap \cl{T}_{vR}$. 
By \eqref{eq:desuspensionposet}, $(u,z) \in Y_D$.
Conversely, suppose that $(u,z) \in Y_D$.
Then $u \in \cl{T}_{Lv}$ and $z \in \cl{T}_{vR}=B$ and $u\star z \in D$.
Since $D=\cl{T}_{Lv}$ is a lower ideal by Remark \ref{remark:ULUR ideals}, $z \in D$, hence $z \in B \cap D$ and it follows that $(u,z) \in \pi_2^{-1}(S)$.

Now consider the poset map $\pi_{2,R} \colon \comp{R} \xrightarrow{(u,z) \mapsto z} R$.
Then $S$ is a lower ideal in $R$.
We claim that $\pi_{2,R}^{-1}(S)=Y_D \cap Y_E$.
To see this, consider $(u,z) \in \pi_{2,R}^{-1}(S)$.
Then $z \in S \subseteq R$ and $u \star z \in R$.
Since $R=D \cap E$ is a lower ideal as the intersection of two lower ideals in $\cl{T}$, we deduce that $u,z \in R$.
Also, $z \in S= D \cap B = \cl{T}_{Lv} \cap \cl{T}_{vR}$ and $u \in R \subseteq D=\cl{T}_{Lv}$.
It follows that $(u,z) \in Y_D \cap Y_E$ since $u\star z \in R = D \cap E$.
Conversely, suppose that $(u,z) \in Y_D \cap Y_E$.
Then $u \in D = \cl{T}_{Lv}$ and $z \in \cl{T}_{vR}=B$ and $u \star z \in D \cap E=R$.
Since $R$ is a lower ideal, $u,z \in R$, hence $u \in D \cap R=R$ and $z \in B \cap R=S$.
We deduce that $(u,z) \in \pi_{2,R}^{-1}(S)$.

Since $R \subseteq D$ it follows that $\comp{R} \subseteq \comp{D}$ and we consider the maps
\[
\comp{R} \hookrightarrow \comp{D} \xrightarrow{\pi_2} D.
\]
The composition is the map $\comp{R} \xto{\pi_{2,R}} R \hookrightarrow D$.
Therefore, by taking the preimage of $S=B \cap R$ we get
\[
Y_D \cap Y_E \hookrightarrow Y_D \xrightarrow{\pi_2} S
\]
where $\pi_2$ and the composition induce homotopy equivalences by  Lemma~\ref{lem:projection}.
Hence $|Y_D\cap Y_E|\to|Y_D|$ is a homotopy equivalence. 
The inclusions are subcomplex inclusions, and since $Y(T) = Y_D \cup Y_E$, \[|Y(T)|\simeq|Y_E|.\]

Recall that $D=\cl{T}_{Lv}$.
Hence, if $(u,z) \in Y_E$ then $u \star z \in E$ so $u \in D \cap E=R$ and $z \in E$.
Consider $\pi_1:Y_E\xrightarrow{(u,z) \mapsto u} R$.
For any $u \in R$ the upper fibre over $u$, i.e. the comma category $(u \downarrow \pi_1)$ which is the induced subposet $\{(u',z) \in Y_E : u \leq u'\}$ retracts by $(u',z)\mapsto(u,z)$ onto the exact fibre $\pi_1^{-1}(u)$; the retraction is well defined because deleting letters from $u'$ to obtain $u$ keeps $(u,z)$ in $Y_E$.  
In that fibre the possible $z$ are all nonempty subwords of one suffix of $\alpha$. 
Since $z \in \cl{T}_{vR} \cap \langle \alpha \rangle = \langle vw \rangle$, this suffix starts at the later of $v$ and the last letter of $u$ in $\alpha$. 
Its first letter may coincide with the last of $u$ by Definition~\ref{defn:compatible pairs}. 
The suffix itself is therefore a maximum. 
Quillen's Theorem A, Theorem~\ref{thm:Quillen A}, gives $|Y_E|\simeq|R|$.
This proves $|Y(T)| \simeq |I(\Pi)|$ and Theorem~\ref{thm:suspension} gives the assertion about $X(T)$.
\end{proof}

\begin{proof}[Proof of Theorem~\ref{thm:d=2}]
First suppose $K \neq \varnothing$. 
Order its vertex set $V$ arbitrarily and put two new letters $a<b$ before all of $V$. 
For $A\subseteq V$ write $A^\uparrow$ and $A^\downarrow$ for its increasing and decreasing listings. 
For each facet $H$ of $K$ form the permutation defined by the one-line word
\[
 \rho_H=b\,(V\setminus H)^\downarrow\,a\,H^\uparrow.
\]
Set $\Pi=\{\rho_H:H\text{ a facet of }K\}$ and put
\[
 L=I(\Pi).
\]
Let $L-a$ denote the subcomplex of $L$ containing all faces which avoid $a$, i.e. $L-a=\{ \sigma \in L : a \notin \sigma\}$.
We claim that $L-a$ is a cone with apex $b$.
Indeed, if $\sigma$ is a face of $L-a$ which avoids $b$ then its increasing listing is a subword $w$ of $\rho_H \in \Pi$  which does not contain $a$ nor $b$, then adding $b$ to $\sigma$ and writing in increasing listing prefixes $w$ with $b$ which remains a subword of $\rho_H$ since $b$ appears first. Therefore, $\sigma \cup \{b\}$ is a face of $L-a$ (note that this argument wouldn't work if $a \in \sigma$ because prefixing $b$ does not necessarily keep $b w$ in increasing order).
The star of $a$ in $L$ is clearly a contractible subcomplex of $L$ and its intersection with $L-a$ is exactly the link of $a$ in $L$.
We claim that 
\[
\OP{Lk}_a(L)=K.
\]
Indeed, if $H$ is a face of $K$ then the suffix $a \, H^\uparrow$ of $\rho_H$ is in increasing order which implies that $H \in \OP{Lk}_a(L)$. Hence, $K \subseteq \OP{Lk}_a(L)$.
Conversely, suppose that $\sigma \in \OP{Lk}_a(L)$.
Then $\{a\} \cup \sigma$ is a face of $L$, hence written in increasing order it is a subword of some $\rho_H$ which contains $a$.
Since $a$ is minimal in the alphabet, in increasing listing $\{a \} \cup \sigma$ forms a subword of $a\,H^\uparrow$, and in particular $\sigma \subseteq H$. So $\sigma$ is a face of $K$ since $H$ is. It follows that $\OP{Lk}_a(L) \subseteq K$.

Since  $L-a$ and $\OP{St}_a(L)$ are contractible and since $(L-a) \cap \OP{St}_a(L) = \OP{Lk}_a(L)=K$,
\[
|L| = |L-a| \cup |\OP{St}_a(L)| \simeq \Sigma |K|. 
\]
Applying Lemma~\ref{lem:increasing-desuspension} to $\Pi$ gives $T \subseteq \OP{Sym}(\{a,b\} \cup V \cup \{v\})$ such that $|Y(T)|\simeq |I(\Pi)|=|L| \simeq \Sigma|K|$ and $X(T)\simeq\Sigma^2|K|$. 
If $m=|V|$, this construction uses $m+3$ letters and at most one more permutation than the number of facets.

If $|K|=\varnothing$, use the convention $\Sigma\varnothing=S^0$ of \cite[\S1]{CLM}. 
The two words $12$ and $21$ give two intervals with common endpoints, so $X(S_2)\cong S^1=\Sigma^2\varnothing$.
\end{proof}

%
%
\section{\texorpdfstring{$\Sigma \RP^2$}{The suspension of RP2} as a permutation complex}\label{sec:RP2}

\subsection{Proof of Theorem \ref{thm:Sigma RP2}}

Let $g=(1\,2\,4\,8\,5\,7\,3)$ and $G=\langle g\rangle \leq S_8$.
Let $U$ denote the injective words represented by the permutations in $G$.
We will use the explicit description of the  desuspension  poset $Y(U)$ in Theorem~\ref{thm:suspension}, show that $|Y(U)|\simeq \RP^2$ and deduce that $X(G) \simeq \Sigma \RP^2$.

\paragraph{Exponent coordinates for the moving letters.}
Let $g=(1\,2\,4\,8\,5\,7\,3)$, let $G=\langle g\rangle$, and choose the fixed letter $v=6$ in Definition~\ref{defn:desuspension}.
We use the orbit of $1$ to label the seven moving letters $x \in \{1,2,3,4,5,7,8\}$ by means of their {\bf exponent coordinate} which is the unique $j\in\ZZ/7$ such that $x=g^j(1)$. 
We use $\ast$ for the fixed letter. 
The full correspondence on the moving orbit is
\[
\begin{array}{c|rrrrrrr}
 j&0&1&2&3&4&5&6\\ \hline
 g^j(1)&1&2&4&8&5&7&3
\end{array}
\]

\begin{example}
The moving letter $3=g^6(1)$ has coordinate $6$, while the fixed letter $6$ is written $\ast$.
In exponent coordinates the identity element is written $\sigma_0=0\,1\,6\,2\,4\,\ast\,5\,3$.
\end{example}

We will write $\sigma_i$ where $i \in \ZZ/7$ for the word for $g^i \in G$ written in exponent coordinates.
Throughout the proof we will use words in $G$ written in exponent coordinates instead of the original alphabet.
As we have seen the example above, 
\[
\sigma_0=0\,1\,6\,2\,4\,\ast\,5\,3.
\]
Let $\tau_i$ add $i$ modulo $7$ to every digit of a word and leave $\ast$ fixed.
Since $g^i(g^j(1))=g^{i+j}(1)$, the one-line word of $g^i$ in exponent coordinates is $\sigma_i=\tau_i(\sigma_0)$. 
For example $\sigma_1=1\,2\,0\,3\,5\,\ast\,6\,4$. 
Translation relabels the letters in their displayed order. 
In the proof, juxtaposed digits such as $53$ denote ordered words in exponent coordinates.

We fix $U=G$ and with the notation of Theorem \ref{thm:suspension} we write $Y=Y(U) \subseteq \comp{U}$.

\begin{definition}\label{def:rp2-R}
For $z\in \cl{U}_{\ast R}$, write $\widehat z=z$ if $z$ begins with $\ast$, and $\widehat z=\ast z$ otherwise. 
The only possible occurrence of $\ast$ in $z$ is at its beginning. 
Let $Q\subseteq Y$ be the induced subposet of $Y$ defined by
\[
 Q=\{(u,z)\in Y:(u,\widehat z)\in Y\}.
\]
\end{definition}
For $(u,z) \in Q$, a single facet $\sigma \in G$ witnesses the cut at $\ast$, with all the moving letters of $u$ before $\ast$ and all those of $z$ after it. 
In $Y$  the facets witnessing $u\in \cl{U}_{L\ast}$ and $z\in \cl{U}_{\ast R}$  may be different. 
For example, $(5,5)$ (in exponent coordinates) belongs to $Y$ by the shared-endpoint clause of compatibility. 
It lies outside $Q$, since a single occurrence of $5$ cannot lie on both sides of $\ast$.

\begin{proposition}\label{prop:R*}
$Q$ is a lower ideal in $Y$ and $|Q| \simeq *$.
\end{proposition}
\begin{proof}
Suppose $(u',z') \leq (u,z)$ and that $(u,z) \in Q$.
The same $\sigma \in U$ which witnesses the compatibility of $(u,\widehat z)$ also witnesses that of $(u',\widehat{z'})$ since $\widehat{z'} \leq \widehat{z}$.

On $Q$ there are order-preserving maps with the pointwise inequalities
\[
 (u,z)\ \leq\ (u,\widehat z)\ \geq\ (u,\ast).
\]
The last map retracts $Q$ onto the pairs $(u,\ast)$ with $u\in \cl{U}_{L\ast}$.
Proposition \ref{prop:order-homotopy} and Lemma~\ref{lem:prefix-suffix-contractible} now give $|Q|\simeq |\cl{U}_{L\ast}|\simeq *$.
\end{proof}
Regard the poset $\cl{U}_{\ast R}$ as a small category and consider its opposite category
\[
\Ical = (\cl{U}_{\ast R})^{\op}.
\]
For any  $z \in \Ical$ define induced subposets of $\cl{U}_{L\ast}$
\begin{align}
\label{eqn:def F(z)}
& F(z)=\{u : (u,z)\in Y\},
\\
\label{eqn:def K(z)}
& K(z)=\{u : (u,z) \in Q\}=F(\widehat z).
\end{align}
For $z'\leq z$ in $\cl{U}_{\ast R}$, deleting letters gives inclusions $F(z)\hookrightarrow F(z')$ and $K(z)\hookrightarrow K(z')$.
Thus $K\hookrightarrow F$ is a natural transformation of functors $\Ical\to\mathbf{Poset}$. 
Write $P=\cl{U}_{\ast R}$, so $\Ical=P^{\op}$. For $H=K$ or $F$, the contravariant Grothendieck construction over $P$ has objects $(u,z)$ with $u\in H(z)$. An arrow $(u,z)\to(u',z')$ consists of $z\leq z'$ in $P$ and an arrow $u\to H(z'\to z)(u')$ in $H(z)$. The structure functor is inclusion, so the second condition is precisely $u\leq u'$. This gives $Q$ for $H=K$ and $Y$ for $H=F$, with their coordinatewise orders.

Applying the contravariant form of Thomason’s homotopy colimit theorem \cite[Theorem 2.1]{CCG10} to $K,F\colon P^{\mathrm{op}}\to\mathbf{Poset}$ and using naturality with respect to the inclusion $i\colon K\hookrightarrow F$, we obtain the following commutative square.
\[
\xymatrix@C=3.5em@R=2em{
 \displaystyle\hocolim_{\Ical}|K| \ar[r]^{\hocolim |i|} \ar[d]_{\theta_K}^{\simeq}
   & \displaystyle\hocolim_{\Ical}|F| \ar[d]^{\theta_F}_{\simeq} \\
 |Q| \ar@{^{(}->}[r]_{|j|} & |Y| .
}
\]
Here $i:K\hookrightarrow F$ is the natural inclusion, $j:Q\hookrightarrow Y$ is its map of total posets, and the vertical maps are the realised Thomason comparisons with the above identifications. 
Their naturality in $i$ gives commutativity. Both vertical maps are homotopy equivalences since these spaces have CW type.

Consider the functor $D \colon \Ical \to \Top^*$ defined by $D=|F|/|K|$, i.e. $D(z)=|F(z)|/|K(z)|$ for all $z \in \Ical$. 
Note that $D(z)=*$ if $z=\widehat{z}$.
Since $|\Ical| \simeq *$ by Lemma \ref{lem:compatible-pair-ideals-contractible}, and since $D$ is the pushout $*_{\Ical} \leftarrow  |K| \to |F|$ in $\Top^{\Ical}$, commutation of coends  (Fubini's Theorem) and the fact that $\hocolim_{\Ical} *=|\Ical| \simeq *$ and that $|Q| \simeq *$ gives
\begin{align*}
\hocolim^*_\Ical D 
&\simeq 
\hocolim_\Ical D
\\ 
\nonumber
&=
\hocolim_\Ical \OP{pushout} (*_{\Ical} \leftarrow K \hookrightarrow F)
\\
\nonumber
&\cong
\OP{pushout} \hocolim_\Ical (*_\Ical \leftarrow K \hookrightarrow  F)
\\
\nonumber
&=
 \OP{pushout}(|\Ical| \leftarrow |Q| \hookrightarrow |Y|) 
\\
\nonumber
&\simeq 
|Y|.
\end{align*}
The last homotopy equivalence follows from the fact that $|Q| \to |Y|$ is the cellular inclusion of CW-complexes, so the pushout is homotopy equivalent to a homotopy pushout, then use $|\Ical|, |Q| \simeq *$.

Let $j:\C\hookrightarrow \Ical$ be the inclusion of the full subcategory of words avoiding $\ast$. 
An arrow of $\Ical$ deletes letters, so every chain starting in $\C$ stays in $\C$. 
For every other starting object $z_0$ we have $\widehat z_0=z_0$ and $D(z_0)=*$. 
Consequently the pointed simplicial replacements of $D$ over $\Ical$ and over $\C$ agree in every degree since in degree $k$ they have the form $\bigvee_{i_0 \to \cdots \to i_k} D(i_0)$.
Therefore
\begin{equation}\label{eq:seven-crown}
 \operatorname{hocolim}^{*}_{\C}D|_\C \simeq \hocolim_\Ical^* D \simeq |Y|.
\end{equation}
In the remainder of this section we will prove that $\operatorname{hocolim}^{*}_{\C}D|_\C \simeq \RP^2$.
This will complete the proof of Theorem~\ref{thm:Sigma RP2}.

\medskip

The moving suffixes right of $\ast$ of the seven generating words $\sigma_0,\dots,\sigma_6$ give all the objects and nonidentity arrows of $\C$. 
With indices in $\ZZ/7$, describe $\C$ as the $1$-dimensional poset with seven elements $v_i$ at level $1$ and seven elements $e_i$ at level $0$
\[
 v_i=i+3,\qquad e_i=(i+5)(i+3)=v_{i+2}v_i,\qquad
 v_{i+2}\longleftarrow e_i\longrightarrow v_i .
\]
Since $2 \in \ZZ/7$ is a generator, this category is isomorphic to the crown $\C_7$ of  Definition~\ref{def:crown cat}.

Our next step is to show that $D(v_i)$ and $D(e_i)$ are all homotopy equivalent to bouquets of circles, to give those circles explicit generators, and to describe the maps $D(v_{i+2}) \leftarrow D(e_i) \to D(v_i)$ in terms of these generators.

Translation via the $\tau_i$'s reduces the calculation to $z=3$ and $z=53$.
Let $\langle w_1,\dots,w_k\rangle$ denote the closure of the $w_i$'s to nonempty subwords.
The order complex of each $\langle w_i \rangle$ is the baricentric subdivision of a simplex which is a cell in the order complex of $\langle w_1,\dots,w_k\rangle$.
Each generating word then gives a simplex, and common ordered subwords specify its common faces with other simplices.

In each row below, $F(z)$ is the union of $K(z)$ with the simplices in the last column.
\[
\begin{array}{c@{\qquad}l@{\qquad}l}
\toprule
 z & K(z) & \text{additional words generating }F(z)\\
\midrule
 3 & \langle01624\ast,\,56402\ast\rangle &60513,\ 1203,\ 453,\ 125\\
 53& \langle01624\ast\rangle             &125,\ 605,\ 45\\
\bottomrule
\end{array}
\]
We verify the table as follows.
For a suffix word $z$ containing only moving letters, $K(z)$ is generated by $L_{\sigma_i}\ast$ for those $i$ with $z\leq R_{\sigma_i}$. For $53$ this gives $i=0$, and for $3$ it gives $i=0,5$.
For $F(z)$, retain just the $\sigma_i$ containing $z$ as a subword, truncate each immediately after the first letter of $z$, and keep the subwords of these prefixes that belong to $\cl{U}_{L\ast}$. Including the truncation letter allows a shared endpoint. Taking the maximal resulting words outside $K(z)$ gives the last column. For instance the prefixes for $53$ are $01624\ast5,45,5,605$ at indices $0,4,5,6$, respectively. All entries can be checked from the following list.
\[
\begin{array}{c@{\qquad}l}
\toprule
\sigma_0 & 0 \, 1 \, 6 \, 2 \, 4 \, \ast \, 5 \, 3
\\ 
\sigma_1 & 1 \, 2 \, 0 \, 3 \, 5 \, \ast \, 6 \, 4
\\
\sigma_2 & 2 \, 3 \, 1 \, 4 \, 6 \, \ast \, 0 \, 5
\\
\sigma_3 & 3 \, 4 \, 2 \, 5 \, 0 \, \ast \, 1 \, 6
\\
\sigma_4 & 4 \, 5 \, 3 \, 6 \, 1 \, \ast \, 2 \, 0
\\
\sigma_5 & 5 \, 6 \, 4 \, 0 \, 2 \, \ast \, 3 \, 1
\\
\sigma_6 & 6 \, 0 \, 5 \, 1 \, 3 \, \ast \, 4 \, 2
\\
\bottomrule
\end{array}
\]
In the $z=3$ row consider $U=\langle60513,1203,453\rangle$, a cone with apex $3$. 
Its intersection $A=U\cap K(3)$ consists of the path $6,0,1,2$ on the edges $60,01,12$ and the two isolated vertices $4,5$. 
Choose $0,4,5$ as representatives of the three components, and let $J\subset U$ be the union of their three edges to the apex.
The map of pairs $(J,J\cap A)\hookrightarrow(U,A)$ is a homotopy equivalence on each of the two entries because $J$ and $U$ are contractible, and $J\cap A$ consists of one point in each contractible component of $A$. 
Both pairs are CW pairs, so the induced map $J/(J\cap A)\to U/A$ is a based homotopy equivalence on cofibers.
The smaller quotient is the graph with three edges from the quotient point to the apex~$3$.

Use $03$ as a reference path and compose paths from left to right.
For $x\in\{0,1,2,4,5,6\}$ write $\rho_x=[(x3)(03)^{-1}]$, the path from $x$ to $3$ to $0$.
The triangles on the edges of the path in $A$ identify the four corresponding paths to the apex after $A$ is collapsed. 
Thus,
\begin{equation}\label{eqn:rhoi}
 \rho_0=\rho_1=\rho_2=\rho_6=1,\qquad \rho_4=a,\qquad \rho_5=b ,
\end{equation}
where $a,b$ freely generate the graph group. 
For any edge $xy$ in the base of the cone $U$, the triangle $xy3$ gives 
\begin{equation}\label{eqn:xyrho}
[xy]=\rho_x\rho_y^{-1} \qquad ([x,y] \in U \setminus \{3\}).
\end{equation}
The remaining triangle $125$ meets $K(3) \cup U$ in the edge $12$ and the vertex $5$, all in $K(3)$.
It retracts onto $12 \cup 15$ relative to this intersection. 
Consequently its contribution to $D(3)=|F(3)|/|K(3)|$ is a third circle, wedged at the quotient point, with generator $t=[15]$.
This gives a based bouquet of circles model with free basis $a,b,t$.

In the edge row $z=53$ the extra simplices form a cone with apex $5$.
Their intersection with $K(53)$ is the edge $12$ together with the isolated vertices $0,6,4$. 
Using $1,0,6,4$ as representatives gives the same comparison of pairs, now with four edges from the quotient point to the apex. 
With $15$ as reference path a free basis for this second bouquet is
\[
 \ell_0=(05)(15)^{-1},\qquad
 \ell_6=(65)(15)^{-1},\qquad
 \ell_4=(45)(15)^{-1}.
\]
We now calculate the maps $D(e_i) \to D(v_i)$ and $D(e_i) \to D(v_{i+2})$ with respect to these bases.
Let $a_i,b_i,t_i$ denote the translates of $a,b,t$ at $v_0$ to  $v_i$.
Replace $t_i$ by 
\[
h_i=b_i^{-1}t_i^{-1}
\] 
in this free basis.
Each arrow keeps the first word and deletes one letter of the second word. 
The induced maps of quotient spaces act on based loops as follows.
\[
\begin{array}{c@{\qquad}c@{\qquad}c}
\toprule
 \text{edge loop}&e_i\to v_{i+2}
                 &e_i\to v_i\\
\midrule
 \tau_i\ell_0 & b_{i+2} & h_i\\
 \tau_i\ell_6 & a_{i+2} & h_i\\
 \tau_i\ell_4 & 1       & a_i h_i\\
\bottomrule
\end{array}
\]
It suffices to check the table for $i=0$. 
For $e_0 \to v_0$, i.e. at the endpoint $3$, use \eqref{eqn:rhoi} and \eqref{eqn:xyrho} to check that the paths $05,65,45$ represent $b^{-1},b^{-1},ab^{-1}$. 
The reference path $15$ represents $t$. 
For $e_0 \to v_2$, i.e. at the endpoint $5$, translate by $-2$ to express the four paths $05,65,45,15$ in the coordinates used at vertex $v_0=3$. 
They become $53,43,23,63$. 
Following each by $(03)^{-1}$ gives the classes $b,a,1,1$, respectively. 
The common return path $63$ cancels when the reference path is inverted, giving the left-hand column.

\medskip\noindent
We now make a simultaneous change of bases for the fundamental groups of the bouquets of circles $D(v_i)$ and $D(e_i)$.
At $v_i$ use the three loops
\[
 x_i=a_i,\qquad y_i=b_i a_i^{-1},\qquad z_i=a_i h_i .
\]
At $e_i$ write $L_j=\tau_i\ell_j$ for $j=0,6,4$ and define a new basis
\[
 s_i=L_6L_4^{-1},\qquad p_i=L_0L_6^{-1},\qquad q_i=L_4 .
\]
These are changes of free basis. Their inverses are $a_i=x_i,\ b_i=y_i x_i,\ h_i=x_i^{-1}z_i$ and $L_4=q_i,\ L_6=s_iq_i,\ L_0=p_is_iq_i$.
In these bases the preceding table becomes
\begin{equation}\label{eqn:table change base}
\begin{array}{c@{\qquad}cc}
\toprule
 &e_i\to v_{i+2}&e_i\to v_i\\
\midrule
 s_i&x_{i+2}&x_i^{-1}\\
 p_i&y_{i+2}&1\\
 q_i&1&z_i\\
\bottomrule
\end{array}
\end{equation}
For example, the right-hand image of $s_i$ is $h_i(a_i h_i)^{-1}=a_i^{-1}$. 
This cancellation takes place in the based fundamental group, so the table determines the based homotopy class on each circle.

Let $W$ be the following strict diagram of bouquets of $S^1$.
At $v_i \in C$ take $W(v_i) =\vee_{x_i,y_i,z_i} S^1$ of three circles.
Similarly, $W(e_i) = \vee_{s_i,p_i,q_i} S^1$ is a wedge of three oriented circles.
For $W(e_i \to v_i)$ and $W(e_i \to v_{i+2})$ we pair the symbols $s \leftrightarrow x, \, p \leftrightarrow y$ and $q \leftrightarrow z$, and we map the circles via the identity maps, the reflection map, or the trivial map to the basepoint according to the recipe in the table \eqref{eqn:table change base}.

We now get homotopy equivalences $\Phi(v_i) \colon W(v_i) \to D(v_i)$ and $\Phi(e_i) \colon W(e_i) \to D(e_i)$ by mapping the wedges of three circles to their corresponding loops which generate the fundamental groups of the target spaces.
These are homotopy equivalences and they give rise to a natural transformation $\Phi \colon W \to D$ in the homotopy category of pointed spaces.
That is, the diagrams in \ref{eqn:crown homotopy squares} commute up to pointed homotopy with $W$ in place of $A$ and $D$ in place of $B$.
By Lemma \ref{lem:crown homotopy natural transformation},
\begin{equation}\label{eqn:hocolim D W}
\hocolim_\C^* D|_\C \simeq \hocolim_\C^* W.
\end{equation}
The point of the base change is that $W$ splits as the wedge sum of three functors $W_j \colon \C \to \Top^*$ corresponding to the rows of \eqref{eqn:table change base}.
The first row has one reflection per step of the seven-cycle $0,2,4,6,1,3,5,0$. Reversing the traversal interchanges the identity and reflection ends and gives Example~\ref{example:crown RP2}. The last two rows are the two cases of Example~\ref{example:crown null}.
We deduce that
\[
\hocolim^* W \simeq 
\hocolim^* \bigvee_{j=1}^3 W_j  \simeq 
\bigvee_{j=1}^3 \hocolim^*_\C W_j \simeq \RP^2.
\]
Together with \eqref{eq:seven-crown} and \eqref{eqn:hocolim D W} we deduce that $|Y| \simeq \RP^2$ and this completes the proof.
\hfill $\Box$

\subsection{No derangements can be included in \texorpdfstring{$G$}{G}}

\begin{proof}[Proof of Proposition \ref{prop:no derangements RP2}]
Let $P$ denote the poset of the non-empty subwords of all $\sigma \in G$.
Consider a derangement $h \in G$.
Left multiplication by $h$ relabels every letter of every word by $h$ and therefore induces a poset automorphism of $P$. A nonempty word fixed by $h$ would have every letter fixed, which is impossible for a derangement. A fixed point of $|P|$ would lie in the interior of a unique simplex, whose chain would consequently be preserved setwise by $h$. An order-preserving permutation of a finite chain fixes each of its elements. This would give a fixed word, so $h$ acts without fixed points on $X(G)$.

On the other hand, by assumption $X(G)$ is path connected and $H_*(X(G),\mathbb Q)=\mathbb Q$ at degree $0$ only, so any self map of $X(G)$ has Lefschetz number $1$.
In particular this is the case for the map $h \colon X(G) \to X(G)$ induced by the derangement $h$, so by the Lefschetz fixed point theorem it has a fixed point, a contradiction.
So $G$ cannot contain derangements. 

If $G \leq S_n$ is transitive then by Burnside's orbit-counting formula
\[
\frac{1}{|G|}\sum_{h\in G}|\operatorname{Fix}(h)|=1.
\]
The identity fixes $n>1$ letters; if every element fixed at least one letter, the average would exceed $1$. 
Hence $G$ must contain a derangement, contradiction.
\end{proof}

\bibliographystyle{amsplain}
\bibliography{suspension-v04}

@article{BW,
  author  = {Bj{\"o}rner, Anders and Wachs, Michelle L.},
  title   = {On lexicographically shellable posets},
  journal = {Transactions of the American Mathematical Society},
  volume  = {277},
  number  = {1},
  year    = {1983},
  pages   = {323--341},
  doi     = {10.1090/S0002-9947-1983-0690055-6}
}

@article{CCG10,
  author  = {Carrasco, Pilar and Cegarra, Antonio M. and Garz{\'o}n, Antonio R.},
  title   = {Nerves and classifying spaces for bicategories},
  journal = {Algebraic \& Geometric Topology},
  volume  = {10},
  number  = {1},
  year    = {2010},
  pages   = {219--274},
  doi     = {10.2140/agt.2010.10.219}
}

@article{CLM,
  author  = {Chach{\'o}lski, Wojtek and Levi, Ran and Meshulam, Roy},
  title   = {On the topology of complexes of injective words},
  journal = {Journal of Applied and Computational Topology},
  volume  = {4},
  number  = {1},
  year    = {2020},
  pages   = {29--44},
  doi     = {10.1007/s41468-019-00039-6},
  note    = {\url{https://doi.org/10.1007/s41468-019-00039-6}}
}

@misc{Dugger,
  author = {Dugger, Daniel},
  title  = {A primer on homotopy colimits},
  url    = {https://www3.nd.edu/~stolz/2021S_Math80440/hocolim.pdf},
  note   = {Section~4. \url{https://www3.nd.edu/~stolz/2021S_Math80440/hocolim.pdf}}
}

@article{Farmer,
  author  = {Farmer, F. D.},
  title   = {Cellular homology for posets},
  journal = {Mathematica Japonica},
  volume  = {23},
  number  = {6},
  year    = {1978/79},
  pages   = {607--613}
}

@misc{Govc26,
  author        = {Govc, Dejan},
  title         = {Fundamental groups of permutation complexes},
  year          = {2026},
  howpublished  = {arXiv:2611.11362},
  eprint        = {2611.11362},
  archiveprefix = {arXiv},
  url           = {https://arxiv.org/abs/2611.11362},
  note          = {\url{https://arxiv.org/abs/2611.11362}}
}

@book{Hatcher,
  author    = {Hatcher, Allen},
  title     = {Algebraic Topology},
  publisher = {Cambridge University Press},
  year      = {2002},
  url       = {https://pi.math.cornell.edu/~hatcher/AT/ATpage.html},
  note      = {Proposition~0.17 and Section~3.2.
               \url{https://pi.math.cornell.edu/~hatcher/AT/ATpage.html}}
}

@incollection{QuillenK,
  author    = {Quillen, Daniel},
  title     = {Higher algebraic {$K$}-theory {I}},
  booktitle = {Algebraic {$K$}-Theory {I}: Higher {$K$}-Theories},
  series    = {Lecture Notes in Mathematics},
  volume    = {341},
  publisher = {Springer},
  year      = {1973},
  pages     = {85--147},
  doi       = {10.1007/BFb0067053},
  note      = {\url{https://doi.org/10.1007/BFb0067053}}
}

@article{TurWill19,
  author  = {Turchin, Victor and Willwacher, Thomas},
  title   = {{Hochschild-Pirashvili} homology on suspensions and representations
             of {$\mathrm{Out}(F_n)$}},
  journal = {Annales scientifiques de l'{\'E}cole normale sup{\'e}rieure (4)},
  volume  = {52},
  number  = {3},
  year    = {2019},
  pages   = {761--795},
  doi     = {10.24033/asens.2396}
}
\end{document}